\documentclass[11pt]{article}

\usepackage{amsmath, amsfonts, amssymb, amsthm,  graphicx, mathtools, enumerate, float}
\usepackage[style=authoryear-comp]{biblatex} 
\usepackage[CJKbookmarks=true,
            bookmarksnumbered=true,  
			bookmarksopen=true,
			colorlinks=true,
			citecolor=blue,
			linkcolor=blue,
			anchorcolor=red,
			urlcolor=blue]{hyperref}
\usepackage{hyperref}

\let\Sec=\S
\def\one{\mathbf{1}}

\def\B{{\mathcal B}}
\def\F{{\mathcal F}}
\def\G{\mathcal{G}}

\def\State{{\mathcal S}}
\def\Real{\mathbb{R}}
\def\Nat{{\mathbb N}}
\def\K{{\mathcal K}}
\def\S{{\mathcal S}}
\def\U{{\mathcal U}}

\def\X{{\mathcal X}}

\def\Prob{{\mathbb P}}
\def\QProb{{\mathbb Q}}

\def\Fr{{\mathbb F}}
\def\dscf#1#2{{#1}^{\downarrow {#2}}}

\def\norm#1{\Vert{#1}\Vert}
\def\normsq#1{\Vert{#1}\Vert^2}
\def\vhalf{\textstyle{1\over 2}}
\font\tenbf=cmb10
\def\subdot{{\hbox{\tenbf .}}}
\def\dom{\mathop{\rm dom}\nolimits}
\def\ave{\mathop{\rm ave}\nolimits}
\def\cov{\mathop{\rm cov}\nolimits}
\def\var{\mathop{\rm var}\nolimits}

\def\indep{\mathrel{\rlap{$\perp$}\kern2pt\mathord{\perp}}}
\def\HRindep{\mathrel{\check{\rlap{$\perp$}\kern3.0pt\mathord{\perp}}}}
\def\given{\mid}
\def\sqplus{\boxplus}
\def\Quote#1{\lq\lq{#1}\rq\rq}

\title{Can causal inference be fixed?}

\author{Peter McCullagh}

\begin{document}
\maketitle

\begin{abstract}
Causal inference is a sprawling topic, and it hard to identify a common thread beyond counterfactualism.   
Another common theme is random sampling, with population relative frequency as probability and population average as the inferential target.
This paper argues that random sampling in scientific work is a myth, 
and the population concept is an abstraction so that population average is not a well-defined or natural target.
Moreover, frequentism has undesirable consequences such as component-wise independence, which renders it unfit for many purposes.
These criticisms do not apply to the classical regression model, which is a stochastic process
in which every pair of samples having the same structure also have the same sampling distribution.
Random sampling is not needed.
Unlike a covariate, treatment is an intervention associated with a Markov kernel,
i.e.,~a list of sampling distributions, one for each possible assignment~$T$.
In every case, the parameter space is a Cartesian product $\Theta_0 \times \G$, where $\Theta_0$ is the set of null processes such that $Y \indep_\theta T$, and $\G$~is a group consisting of treatment effects.
In this way, the group action carves out an orbit, or $T$-dependent flow, in the space of probability distributions.
Our conclusion is that counterfactuals are not needed;
random sampling is not needed;
population average is not a natural target, and frequentism as probability is a dead end.
\end{abstract}

\section{Causal inference}
Much of the causal literature is based on counterfactuals, a counterfactual variable being a real units-by-treatments array.
Notionally, $Y_{u, t}$~is the outcome that would be observed if treatment~$t\in[k]$ were assigned to unit~$u\in\U$.
A counterfactual process is a probability distribution $\QProb$ on $\Real^{k\U}$,
which may be interpreted either as a stochastic process indexed by~$\U$ with state space~$\Real^k$,
or a real-valued process indexed by $\U\times[k]$.

Ordinarily, it is not possible to observe more than one treatment for each unit, so every real sample consists of a
finite subset together with a treatment assignment.
In that case, the counterfactual concept is not needed \parencite{dawid2000}.
Dawid's conclusion may be irrefutable, but in my view it is not the most damaging criticism of the genre.

A major part of the causal literature is based on three principles borrowed from the finite-population sampling literature.
First is population finiteness;
second is random sampling; 
third is population average as the inferential target.
In my view, none of these is acceptable as a basis for scientific research.

First, the population is almost invariably a mathematical abstraction, seldom concrete or clearly delineated, and rarely finite.
For example, every plot in a field trial has a spatial component, so the population may be envisaged as some class of planar subsets.
It is not obvious which planar subsets are included in~$\U$ and which are not, or why this should matter.
Likewise, every biological population evolves in time, so the population of sixth graders in an educational-testing context is locally finite,
but not static.
The important point is not so much whether the overall population is finite or infinite, but whether it is concrete, clearly delineated, 
and fully accessible for sampling.

For the second part, many probability calculations in the causal literature are based on random sampling and population frequency.
Yet, evidence of random sampling is hard to find.
Books on experimental design offer ample advice on \emph{targeted\/} selection, partly to ensure homogeneity within blocks,
but also to broaden the scope by encouraging heterogeneity between blocks.
Random selection is seldom part of that conversation.

Reliance on population frequency as the definition of probability has an unfortunate side effect, namely that values for distinct units are necessarily independent.
This is an unacceptable restriction in areas of application where spatial or temporal correlation is an agreed fact.

Given that the population is an abstraction, not concrete or clearly delineated, the notion of population average is suspect.
It is suspect mathematically in the sense that the limit may not exist for an infinite population.
It is suspect statistically in the sense that targeting the overall average as \emph{the causal effect},
without checking whether the value is approximately constant in identifiable strata could be construed as professional misconduct.

Despite these remarks, the view taken in this paper is that causal inference can be rescued---mainly by abandoning population finiteness, frequentism, and population average as the inferential target.

\section{Randomness}\label{sec-intro}
\subsection{Sources}
One of the most vexing questions in all of applied statistics is
\Quote{Where does the random variation come from?}.
The question is vexing not because it is inappropriate or misguided, but because it is natural and ever-so-slightly off-target.
A more productive line of inquiry takes the existence of variation for granted,
with zero variation as a special case.
It insists on a definition and focuses on its nature or structure,
its decomposition into simpler components, its mathematical symmetries, and so on.

From the perspective of measure-theoretic probability, random variation is
nothing more than a probability distribution, and a random variable
\[
(\Omega, \F, \QProb) \buildrel Y \over \longrightarrow(\Omega', \F', \Prob)
\]
is a homomorphism of probability spaces.
This formulation is mathematically elegant, self-contained, and logically unassailable.
However, a random variable $Y \colon\Omega\to\Omega'$ means only that a random object $\omega \sim \QProb$ in $\Omega$ has
a random image $Y(\omega) \sim \Prob$ in $\Omega'$.
The realization that $Y$~serves only to transport randomness from one space to another
is likely to befuddle and disappoint any statistician seeking the source of original variation in measure-theoretic probability.
By appearing to promise more than it delivers, the term \emph{random variable\/} looks
like a triumph of marketing over substance.

In the literature on random sampling from a finite population,
the population value is a fixed function $Y\colon \U \to \Real$,
a sample of size~$n$ is a 1--1 function $\varphi\colon [n]\to\U$,
and the sample value is the composition $Y\!\varphi \colon [n]\to\U$.
A \emph{simple random sample\/} is a random element
uniformly distributed on the space $\dscf \U n$ of samples,
while the observation $Y\!\varphi \sim \Fr_n$ is a random $n$-tuple
\[
\varphi \sim (\dscf \U n, 2^{\dscf\U n}, \hbox{unif}) \buildrel Y \over \longrightarrow (\Real^n, \F_n, \Fr_n).
\]
Here, at last, the randomness is traced back to its source, namely random selection of units.
Probability in this \lq objective\rq\ sense is ultimately synonymous with uniformity on permutations $\sigma\colon\U\to\U$, the image under $Y$ being the permutation mixture~$\Fr_N(A) = \#\{\sigma \colon Y\!\sigma \in A\}/N!$.
This is the logical-positivist definition of probability espoused by \autocite{vonmises1939, vonmises1941}.
The same conception of probability as population relative frequency is a mainstay of causal inference, which means that deterministic counterfactualism is a special case of frequentism.
For example, the symbol $\Pr[\cdot]$ in \textcite{hernan2020},  coincides exactly with $\Fr_1$.

\subsection{Stochastic models}
While random selection does occur in current-population surveys and account auditing, my own experience confirms \textcite[\Sec14.1]{bailey2008}, 
who argues that the practice is extremely rare in scientific research.
This paper distinguishes frequentism, which is grounded in random sampling,
from stochastic modelling where a suitable family of distributions or processes is manufactured to suit the needs of the application.
Typically, these are regression processes, which use symmetries based on specified covariates and relationships to generate the probabilities.
No random sampling is involved.

Probability in the stochastic sense does not imply independent or identically distributed components, so probability is not frequency, and population frequency is not probability.
Notationally, $\Prob$~means probability in the stochastic sense,
while $\varphi\sim G$~means uniformity on samples, and $Y\!\varphi \sim \Fr$~is the induced distribution in the relative-frequency sense.
Both $\Prob$ and $\Fr$ live on the same outcome space~$\Real^\U$.
Typically, $\Prob$~does not have independent components for distinct units, but $\Fr$~implies either exact or approximate independence if the population is large.
For a derived concept such as independence,
$A \indep_{\Prob} B$ does not imply $A\indep_{\Fr} B$ or vice-versa,
so the meaning of expectation, independence, exchangeability, effects, and so on, depends on which version of probability is intended.

\subsection{Regression model}
The chief purpose of a stochastic model is to provide a framework within which covariate and treatment effects may be described and understood.
To be identifiable, an effect must be associated with an observable label such as a covariate or a relationship defined on the the units.

The literature on regression makes little distinction between different types of covariate other than co-domain properties such as real-valued, binary, nominal, ordered, and so on.
The literature on experimental design emphasizes the targeted selection of units and the random assignment of treatments, while the emphasis in analysis of variance is usually on treatment sum of squares eliminating additive block and covariate effects.
But, other than \textcite{nelder1965a, nelder1965b}, no substantive mathematical distinction is drawn between a treatment factor, a classification factor and a covariate.
Indeed, a factorial model is sometimes seen as a particular case of a regression model.

This article explores the distinctive character of a regression model as a stochastic process in which every pair of samples having the same covariate structure also has the same sampling distribution.
However, treatment is not a covariate, but an assignment or intervention.
The mathematical distinction is that $\Prob$~is also a Markov kernel, which associates with \emph{every\/} assignment~$T$ a probability distribution $\Prob(\cdot \given T)$ on $\Real^\U$.
Thus, $\Prob_u(\cdot \given T_u)$ is a list of distributions, one for every treatment level.

The treatment effect may be a difference of expected values, a ratio of hazards or a ratio of variances, an angular rotation, or a combination of several elementary effects.
In general, it is a group action $\theta \mapsto g\theta$ on the parameter space, with an associated $T$-dependent flow on probability distributions.
In particular, the null subset $\Theta_0 \subset \Theta$ such that $Y \indep_\theta T$ is invariably non-empty.
Some examples are described in \Sec\ref{sec:illustration}.



\section{Terminology}
\subsection{Population, sample, observation}
We begin by defining a few essential terms such as
observational unit, population, sample, response and observation.
Some of these definitions are standard in the literature; others are not.

\smallskip\noindent{\bf Population:}
Throughout these notes, the response $Y \colon \U \to \Real$ is a
real-valued function on the observational units:
the value at $u \in \U$ is denoted either by $Y_u$ or $Y(u)$.
The domain $\U = \dom(Y)$, also called the index set or population,
is typically infinite, possibly countable, possibly not.

In the context of an agricultural field trial, each observational unit is a plot,
and $Y_u$ is the yield on plot~$u$.
Thus, the set of observational units consists of certain planar subsets.
It is seldom necessary in applied work to specify precisely which subsets
are included in $\U$ and which are not.
But, if we must pursue the matter, it is mathematically natural to proceed as if $\U$ were closed under finite unions and intersections.
This means that the empty set is a plot, and $Y(\emptyset) = 0$.
For technical reasons, it may be necessary to restrict $\U$ to bounded Borel subsets, with the understanding that yield is a finitely additive measure.

Concrete finite populations do occur in certain sample-survey applications, opinion polls,
in account auditing, and elsewhere in administrative applications.
But, in my experience, well-defined concrete populations are exceptionally rare in scientific research.
The agricultural field trial makes it clear that the population is a mathematical abstraction
\parencite[\Sec1]{fisher1925}.  
The important point is that to each plot there corresponds a point $u\in \U$,
and that the relevant geometric structure of plots in the field is mirrored by
relations among the points in~$\U$.
It is understood that there may be elements in $\U$ that do not correspond to plots in the field.
For example, the complement of a plot may be a plot in the mathematical sense,
but it need not be recognized as a plot in the agricultural sense.

\smallskip\noindent{\bf Sample:}
A sample of size $n \ge 0$ is a finite ordered list of observational units $\varphi = (\varphi_1,\ldots, \varphi_n)$ that are distinct in~$\U$; the single sample of size zero is the empty list denoted by~$\emptyset$.
It is convenient to introduce the notation $[n] = \{1,\ldots, n\}$ for the set consisting of the first $n$ natural numbers, so that a sample
is a 1--1 function $\varphi \colon [n]\to\U$.
Such functions are called injective, meaning that the components are distinct: 
$\varphi_i = \varphi_j$ in $\U$ only if $i=j$ in $[n]$.

The set of samples of size $n$ is denoted by $\dscf \U n$, 
with the understanding that $\dscf \U 0 = \{\emptyset\}$.
If $\#\U = N$ is finite, the number is
\[
\#\dscf\U n = \dscf N n = N(N-1)\cdots (N-n+1).
\]
The set of all samples is the set of finite ordered subsets
$\dscf \U {} = \bigcup_{n \ge 0} \dscf \U n$, and
 $\# \dscf \U {} = \lfloor N!e\rfloor$ is the integer part of $N! e$ for $N \ge 1$.
The empty subset is a sample, and thus an element in~$\dscf \U {}$.

\smallskip\noindent{\bf Observation:}
To each sample $\varphi =(\varphi_1,\ldots,\varphi_n)$ there corresponds an \emph{observation\/} or \emph{sample value\/} $Y\!\varphi = (Y_{\varphi(1)},\ldots, Y_{\varphi(n)})$ by restriction or composition
\[
[n] \buildrel \varphi \over \longrightarrow \U \buildrel Y \over \longrightarrow \Real.
\]
Since $Y$~is real-valued by assumption, the observation is a point in $\Real^n$.

\smallskip\noindent{\bf Sub-sample:}
For $m \le n$, let $\chi \colon [m] \to [n]$ be a 1--1 map,
and let $\varphi \colon [n]\to\U$ be a sample.
Then the composition $\varphi \chi \colon [m] \to \U$ is a subsample whose image is a subset
of the image of~$\varphi$.
The composition $Y\!\varphi \chi$ is the sub-sample restriction or sub-sample value.

\smallskip\noindent{\bf Average and expectation:}
For $n \ge 1$, the term \emph{sample average} is unambiguous.
In the absence of distributional constraints, the term \emph{population average\/} is similarly unambiguous only if the population is concrete and finite.
Since this paper is concerned chiefly with stochastic processes indexed by an abstract infinite population, the term \emph{population average\/} is used only in circumstances where it is well-defined as a consequence of the process.
In the case of the plant-growth model in \Sec\ref{sec:growth-curves3}, 
the population-average is a well-defined temporal process, but it is not the same as the mean trajectory.

\subsection{Stochastic variable}\label{sec:stochastic_variable}
When we say that the outcome $Y \sim \Prob$ is a random variable or stochastic variable
we mean that $\Prob$~is a probability distribution on $\Real^\U$, and the event $Y \in A \subset \Real^\U$ occurs with probability~$\Prob(A)$.

\smallskip\noindent{\bf Sample distributions:}
Sample projection $Y \mapsto Y\!\varphi$ is a linear transformation
$\varphi^*\colon \Real^\U \to \Real^n$, which carries the distribution $\Prob$ on $\Real^\U$ to $\Prob_\varphi$ on $\Real^n$.
For $A \subset \Real^n$, the probability of the sample event $Y\!\varphi \in A$ is
\[
\Prob_\varphi(A) = \Prob(Y\!\varphi \in A) =
\Prob(\varphi^{*-1} A).
\]
In other words, the sample event $Y\!\varphi \in A$ is identified with the population event
consisting of all points in $Y \in \Real^{\U}$ whose sample projection lies in $A$.

For applications where $\U$ is not finite, it is sufficient to specify the marginal distributions $\Prob_\varphi$ for all finite samples.

\smallskip\noindent{\bf Population frequency:}
The event $Y_u \in A$ is a Bernoulli variable with expectation $\Prob_u(A)$,
and the relative frequency of these events in a finite population is
a random variable $\Fr(A)$ whose mean and variance are
\begin{align*}
E \Fr(A) &= \frac 1 {N} \sum_{u \in \U} E I(Y_u \in A) = \frac 1 {N} \sum_{u \in \U} \Prob_u(A) = \bar \Prob_1(A), \\
\var \Fr(A) &= \frac 1 N\ave\limits_u \bigl(\Prob_u(A)(1 - \Prob_u(A)\bigr) + \frac{N-1} N \ave\limits_{u\neq u'} \cov(Y_u \in A,\, Y_{u'}\in A).
\end{align*}
If the large-population limits exist and the limiting variance is zero, population relative frequency coincides with average probability.
But neither limit is guaranteed, so relative frequency in the population need not coincide with probability in the stochastic sense.

\subsection{Random sample}
Let $G$ be a probability distribution on the set of samples.
A random element $\varphi \sim G$ is a finite ordered subset of $\U$, i.e.,~a random sample.
The sample size is also random, and $\#\varphi = n$ with probability $G(\dscf \U n)$.
In particular, the sample may be empty with positive probability.

\smallskip\noindent{\bf Neutral sample:}
A \emph{neutral sample} is a random element $\varphi \indep Y$, i.e.,~independent of the outcome process.

\smallskip\noindent{\bf Simple random sample:}
A \emph{simple random sample of size~$n\ge0$} is a neutral sample whose distribution
is uniform on~$\dscf \U n$.
For $n \ge 1$, uniformity implies population finiteness $\#\U < \infty$.

\smallskip\noindent{\bf Observation:}
The observation on a neutral sample $\varphi \sim G$ consists of a pair $(\varphi, Y\!\varphi)$ with distribution $G(\varphi)\Prob_\varphi(\cdot)$ on the space $\cup_{n \ge 0}\dscf\U n \times\Real^n$ of sample-value pairs.
In particular, if $\varphi$ is a simple random sample, the population relative frequency
and its expectation are
\begin{equation}\label{eq:msmm}
\Fr_n(A) = \frac 1 {\#\dscf \U n} \sum_{\varphi \in \dscf \U n} I(Y\!\varphi \in A), \qquad
\bar\Prob_n(A) = \frac 1 {\#\dscf \U n} \sum_{\varphi \in \dscf \U n} \Prob_\varphi(A),
\end{equation}
where $\Prob_\varphi$ is the conditional distribution given~$\varphi$,
and $\bar\Prob_n$ is the marginal distribution.
Once again, the marginal distribution need not coincide with the frequency distribution even for large populations where both limits exist.


In most textbooks, the phrase \emph{simple random sample\/} refers to the set of sample units taken from a finite population.
Apart from sample order, this usage is consistent with the definition shown above.
However, the word \lq random\rq\ in the phrase phrase \emph{random sample taken from the population\/},
or the abbreviated version \emph{random sample}, frequently refers to the values, not the units. 
It usually means that the values for any neutral sample are independent and identically distributed.  
To minimize ambiguity, such phrases are avoided in this paper.
Thus, a \emph{simple random sample of size~$n$ from an infinite population\/}
exists only if $n=0$.

\section{Treatment assignment}\label{sec:treatment-assignment}
\subsection{Covariate versus treatment}
Much of this paper is concerned with the nature of the dependence of a response $Y\sim\Prob$ on covariates $X$ and treatment~$T$.
The covariate is a function $\U \to \X$, treatment is a function $\U \to [k]$,
while $(X, T)$ takes values in the product set.
The primary distinction is that $u \mapsto X(u)$ is a fixed attribute, whereas $u \mapsto T(u)$ is an assignable attribute.
In an experimental setting, $\varphi$~is a fixed sample, the assignment $T\!\varphi$ is the outcome of the randomization protocol, and the sample values $(\varphi, X\!\varphi, T\!\varphi)$ are recorded at baseline.

\subsection{Assignment as a Markov kernel}
In the case of a binary treatment, there are two assignments $T_u=0$ and $T_u=1$
to be considered for each unit.
Each assignment is associated with a one-dimensional distribution, either
$\Prob_u(\cdot \given T_u=0)$ or $\Prob_u(\cdot \given T_u = 1)$.
If these distributions are equal, then $Y_u \indep T_u$, and we say that treatment has no effect on the response for that unit.
Marginal independence for every $u \in \U$ does not imply joint independence, so a null treatment effect for every unit does not imply a null effect for larger samples.

For each sample $(\varphi_1, \varphi_2)$ of size two, there are four possible assignments,
each of which is associated with a distribution
$\Prob_{\varphi}(\cdot \given T\!\varphi = (t_1,t_2) \bigr)$ on $\Real^2$.
If all four distributions are equal, then $Y\!\varphi \indep T\!\varphi$ jointly,
and we say that treatment has no effect on the response for that sample.
Joint independence implies $Y_u \indep T_u$ for each unit in the sample.

Let $T \colon \U \to [k]$ be a treatment assignment.
A mapping from assignments $T \in [k]^\U$ to distributions $\Prob(\cdot \given T)$ on $\Real^\U$ is called a Markov kernel.
Under the no-interference assumption, $Y\!\varphi \indep T \given T\!\varphi$, the sample restrictions satisfy
\[
\Prob(Y\!\varphi \in A \given T) = \Prob_\varphi(A \given T\!\varphi);
\]
see \eqref{no-interference}.
If all $k^n$ arms of the sample-restricted kernel are equal, then $Y\!\varphi \indep T$ jointly for that sample.
The statement \lq\lq treatment has no effect on the response\rq\rq\ is equivalent to
the distributional statement $\Prob_\varphi(\cdot \given T=t) = \Prob_\varphi(\cdot \given T=t')$ for 
all assignment arms $t, t' \in [k]^\U$;
equivalently, the joint distribution of $(Y\!\varphi, T)$ is multiplicative.
Most fundamentally, a null treatment effect is a constraint on conditional distributions, not a constraint on outcomes.

\subsection{A block design}
The standard additive Gaussian model with one classification factor $A$, one block factor $B\colon \U^2\to\{0,1\}$, and one treatment factor~$T$ associates with each parameter $\theta$ a list of Gaussian distributions $T \mapsto N(\mu(T), \Sigma(T))$, one distribution for each assignment $T\in [k]^\U$.
In one version, the mean and covariance are
\begin{equation}\label{block-model}
\mu_{u}(T) = \alpha_{A(u)}^{} + \tau_{T(u)}^{},\quad
\Sigma_{u,u'}(T) = \sigma_0^2 \delta_{u,u'} + \sigma_1^2 B(u, u'),
\end{equation}
with constant covariance independent of treatment.
Although $B$~is typically coded as a list of block labels, the version used here is not a covariate.
It is the identity on blocks, an equivalence relation such that $B(u, u') = 1$ if two units belong to the same block, and zero otherwise.
The parameter $\sigma_1^2$~is called the block variance component.
This model is equivariant with respect to permutation of class labels and treatment labels,
and invariant with respect to re-labelling of blocks.

If each factor has six levels, and each $(A,B)$-combination occurs exactly once in the sample,
there are $6^{36}$ mean vectors $\mu(T) \in \Real^{36}$, one for each $T\colon [6^2] \to [6]$.
Of the $6^{36}$ total assignments, only $812\,851\,200$ satisfy the Latin-square constraint,
so the restricted kernel is a much shorter list.
Only one of these comes into play post-randomization, so there is a tendency to ignore the list or forget that it exists.
In this setting, $\tau$~is the treatment effect, and $\tau \in \one$ is equivalent to $Y \indep T$.
For the last remark, the treatment effect is best  regarded as a point in the quotient space $\Real^k\!/\one$ modulo constant vectors, so $\tau\in \one \subset\Real^k$ is equivalent to $\tau = 0$ in $\Real^k\!/\one$.

\section{Regression process}
\subsection{Real-valued process}
A real-valued function $y \colon \U \to \Real$ is a point in $\Real^\U$.
A real-valued stochastic process is a random element $Y\sim \Prob$ with distribution $\Prob$ on $\Real^\U$.

Ordinarily, $\U$~is not finite, in which case the distribution is specified by its finite-dimensional
sample projections
$\Prob_\varphi(A) = \Prob(Y\!\varphi \in A) = \Prob(\varphi^{*-1} A)$.
In order for such a collection of distributions $\Prob_\varphi$ to define a process,
self-consistency in the sense of \textcite{kolmogorov1933} is necessary and sufficient.

\smallskip\noindent{\bf Kolmogorov consistency:}
Let $\varphi \colon [n] \to \U$ be a sample, and let $\chi \colon [m] \to [n]$ be a 1--1 map.
Then the composition $\varphi \chi$ is a subsample $[m] \to \U$ whose image is a subset of the image of~$\varphi$.
The sample values are $Y\!\varphi$ and $Y\!\varphi\chi$ with distributions $\Prob_\varphi$ and $\Prob_{\varphi\chi}$ respectively.
Kolmogorov consistency is a compatibility condition on the collection of finite-dimensional distributions.
For each sample $\varphi$, subsample $\varphi\chi$ and each event $A \subset \Real^m$
\begin{equation}\label{Kolmogorov_consistency}
\Prob_{\varphi\chi}(A) = \Prob_\varphi(\chi^{*-1} A),
\end{equation}
where $\chi^*\colon \Real^n \to \Real^m$ is the sub-sample projection $y \mapsto y\chi$, and the inverse image
$\chi^{*-1}A$ is the set of points $y \in \Real^n$ whose sub-sample projection belongs to~$A$.


\subsection{Group-invariant process}\label{sec:GiP}
Let $\G$ be a group acting on the index set~$\U$.
To each sample $\varphi$ and each $g \in \G$ there corresponds a translated sample $g\varphi$.
If $\Prob_{g\varphi} = \Prob_{\varphi}$ for every translate of every sample, then the process is group-invariant.

Example 1: Let $\U$~be the set of natural numbers, and let $\G$ be the set of finite permutations.
In this case, group invariance is equivalent to infinite exchangeability.

Example 2: Let $\U = \Real^k$ and let $\G = \Real^k$ act on~$\U$ by addition.
Group invariance is equivalent to stationarity.

Example 3: Let $\G$~be the Euclidean group of rigid planar motions, and let $\U$ be the family of planar Borel subsets.
Group invariance is equivalent to stationarity plus isotropy.

\subsection{Covariate}
In each of the examples in the preceding section, the structure of the index set is governed by the choice of group.
For a regression process, the structure is determined by a function $X \colon \U \to \X$ called the covariate.
Each sample $\varphi \colon [n]\to\U$ inherits a sample structure $X\varphi$ by covariate composition, and every pair of samples $\varphi, \psi$ having the same structure also have the same sampling distribution.  In other words,
\begin{equation}\label{X-exch}
X \varphi = X \psi \implies \Prob_\varphi = \Prob_\psi.
\end{equation}
For brevity, such a process is said to be exchangeable modulo~$X$.

Exchangeability is a statement exposing how the available information determines the symmetries in~$\Prob$:
the distribution is invariant with respect to permutations such that~$X = Xg$.
This is not a statement of physical or biological fact, nor is it a statement about population frequencies.

For a neutral random sample $\varphi \sim G$ on $\dscf \U {}$,
the observation $(\varphi, X\!\varphi, Y\!\varphi)$ is distributed as $G(\varphi) \Prob_\varphi(\cdot)$, where $\Prob_\varphi$~is the conditional distribution given the sample, and $X\!\varphi$~is conditionally degenerate.
Exchangeability modulo~$X$ implies that $\Prob_\varphi$~is also the conditional distribution of $Y\!\varphi$ given $X\!\varphi$.

\subsection{Interference}\label{sec:interference}
Exchangeability modulo~$X$ also implies that the sample restriction $X\varphi$ suffices to determine the joint distribution~$\Prob_\varphi$ for that sample.
Thus, extra-sample $X$-values are irrelevant in the sense that $Y \sim \Prob$ implies
\begin{equation}\label{no-interference}
Y\!\varphi \indep X \given X\varphi.
\end{equation}
As described above, $u \mapsto X_u$~is a fixed attribute of each unit, in which case the $X$-distribution is degenerate and \eqref{no-interference} is vacuous.  However, if $X$~contains an assignable or randomizable treatment component, conditional independence is a strong restriction to the effect that $Y\!\varphi$ is conditionally independent of extra-sample assignments given $X\varphi$.
In the classical literature on experimental design, this version of~\eqref{no-interference} is called the \emph{no interference\/} assumption.

\subsection{Interference in a bivariate process}
Let $(Y,X) \sim \QProb$ be a zero-mean Gaussian process  with covariances
\[
\cov(Y_i, Y_j) = 1 + \delta_{i,j} = \cov(X_i, X_j);  \quad \cov(Y_i, X_j) = 1.
\]
Equivalently, $Y_i = \varepsilon_0 + \varepsilon_i$, $X_i = \varepsilon_0 + \varepsilon'_i$, where the $\varepsilon$'s are independent Gaussian variables.
The finite-dimensional bivariate distributions are mutually consistent, meaning that
$\QProb_n(A) = \QProb_{n+1}(A \times \Real^2)$ for every event $A \subset \Real^{2n}$.
However, the conditional distribution given $X[n]$ is Gaussian with mean $E(Y_i \given X[n] ) = n \bar X_n / (n+1) $,
whereas $E(Y_i \given X) = \bar X_{\infty} \neq E(Y_i \given X[n])$, so that \eqref{no-interference} fails.
In other words, sampling consistency of the finite-dimensional bivariate distributions implies sampling consistency of the finite-dimensional conditional distributions only if the no-interference condition is satisfied.


\subsection{Relationship}
A relationship is a function $(u, u') \mapsto R(u,u')$ on pairs of units.
A block factor is a Boolean relation $B \colon\U^2 \to \{0,1\}$ that is reflexive, symmetric, and transitive.
A metric is a non-negative symmetric function satisfying the triangle inequality.
Other examples include familial and genetic relationships among units in a pedigree;
most relationships are symmetric, but familial relationships are not.
                                                                             
In a field trial, the position of each plot may be recorded as a point $X_u$ in $\Real^2$,
from which the inter-plot distances may be computed.
Technically, position is a covariate and distance is a relationship.
The important distinction is not how the information is recorded, but how it is meant to be used.
A factor is invariably coded as a list of labels, but the specific designation
\emph{block factor}, as opposed to a classification or treatment factor, implies that it is the
relationship that is available for modelling purposes, not the covariate.

Let $R\colon \U^2 \to \X$ be a relationship, and let $\varphi$ be a sample of size~$n$.
Then the composition $R\varphi$ is a matrix of order~$n$ whose $(i,j)$ component $R_{\varphi(i), \varphi(j)}$ is a point in~$\X$.
In general, structure is determined by both covariates and relationships.
We say that $\Prob$ is a regression process if every pair of samples having the same structure also have the same sampling distribution
\begin{equation}\label{XR-exch}
(X\varphi, R\varphi) = (X\psi, R\psi) \implies \Prob_\varphi = \Prob_\psi.
\end{equation}
The principle here is that sample distributions are determined by sample structure alone.
This is not to be confused with invariance under the group that preserves $(X, R)$.

\subsection{Group invariance}
Let $X$ be constant, and let $R$ be an equivalence relation consisting of $N_r$ blocks of size~$r$, so that $\sum r N_r = \#\U$ is finite.
Let $\G$ be the group of permutations $\U \to\U$ that preserves block structure, i.e.,~$R_{g(i), g(j)} = R_{i,j}$, 
or $R = g R g'$ in matrix notation, so that $\#\G = \prod (r!)^{N_r}  N_r!$.
A distribution $\Prob$~is $\G$-invariant in the sense of \Sec\ref{sec:GiP}  if $\Prob_{g\varphi} = \Prob_\varphi$ for every~$g\in\G$ and
every sample $\varphi \in \dscf \U {}$.

The action of $\G$ on $\U$ has one orbit for each block size, so the number of orbits is $\#\{r \colon N_r > 0\}$.
Group invariance implies $\Prob_u = \Prob_{u'}$ only if $u, u'$ belong to the same orbit.
By contrast, every sample of size one has the same structure $R_{u,u} = 1$, so \eqref{XR-exch} implies $\Prob_u = \Prob_{u'}$ for all $u\in\U$.                                                            
Similar remarks apply to joint distributions.                                                                                                                                                         

In summary, \eqref{X-exch}~is equivalent to invariance under the group that preserves the covariate,
but \eqref{XR-exch}~is not equivalent to invariance under the group that preserves $(X,R)$
unless $X$ determines the population block size to which each unit belongs.

%
%

\subsection{Regression model}
A regression model is a family of regression process satisfying~\eqref{XR-exch}.
The family may be finite-dimensional or infinite-dimensional.
The choice of covariates and relationships is heavily context-dependent, as is the manner of their deployment.
It is beyond the scope of this paper to offer advice on model formulation, parameter estimation, or model selection,
but the following section offers one non-trivial illustration using non-ergodic processes.

%
%

\section{Illustration}\label{sec:illustration}
\subsection{Growth curves}
This description of a plant-growth study is adapted from chapter~4 of \textcite{mccullagh2022}.
Arabidopsis plants of two genetic types were grown either in standard pots or in pots with added nutrients, approximately 12 plants for each nutrient/genotype pair.
Their heights were measured daily from the date of sprouting for forty days for each plant.

From this information, each observational unit $u = (i,t)$ is a plant-time pair, $Y_i(t)$ is the height at age $t > 0$, and $Y_i(0) = 0$.
Age is a covariate, which is intrinsic to the unit.
Genotype $x(u) = x(i)$ is also a covariate, an attribute of the plant that is constant in time.
The pot type, or nutrient, is a treatment, assignable but constant in time.
Each plant is one experimental unit.
The population of experimental units is infinite, as is the population of observational units.

The representation of each unit as a pair $u = (i, t)$ implies a number of relationships, some of which are relevant for modelling purposes.
First, $(u, u') \mapsto \delta_{i, i'}$ is an equivalence relationship, which is the identity function on plants or experimental units.
Second, both $\delta_{t, t'}$ and $| t - t'|$ are temporal relationships, as is $e^{-|t - t'|}$ and the products
$\delta_{i,i'} \delta_{t,t'}$ and $\delta_{i,i'} e^{-|t - t'|}$.

One goal is to characterize the effects of genotype and nutrients on growth trajectories.
A secondary goal is to characterize the typical growth trajectory for these plants.

\subsection{Homogeneous model}\label{sec:homo}
Exchangeability modulo $X$ implies that the growth trajectories $Y_i(\cdot)$ for
plants of the same genotype with the same nutrient supply, must be exchangeable.
Exchangeability is not a biological fact, but a mathematical consequence of symmetries in the information available.
The following 5-parameter model is a typical Gaussian process for a homogeneous sub-population
having the same genotype and nutrient supply:
\begin{align} \nonumber
    E(Y_{i,t} ) &= \frac t {\alpha + \beta t}, \\ \label{Gaussian_growth_0}
    \cov(Y_{i,t}, Y_{j, t'}) &= \sigma_0^2 \delta_{i,j}\delta_{t,t'} + \sigma_1^2 \delta_{i,j} K(t, t') + \sigma_2^2 K(t, t').
\end{align}
The mean part follows the standard Michaelis-Menten inverse-linear trajectory with two strictly positive parameters.
It is monotone increasing with the following properties:
\[
\mu(0) = 0;\quad \mu'(0) = 1/\alpha; \quad \mu(\infty) = 1/\beta;\quad \mu(\alpha/\beta) = \vhalf\mu(\infty).
\]
Thus, $\alpha^{-1}$ is the initial mean growth rate, $\beta^{-1}$ is the asymptotic mean height, and $\alpha/\beta$~is the time taken to reach one half of that limit.

In the covariances, the Kronecker symbol $\delta_{i,j}$ is a block factor implying independent
and identically distributed contributions for distinct plants, and $\delta_{t,t'}$ implies independent contributions at distinct times.
The identity $Y_i(0) = 0$ also implies $K(0, t) = K(t,0) = 0$.
The particular choice of temporal covariance is not fundamentally important, and the two covariance functions need not be equal, but standard Brownian motion with covariance $K(t, t') = \min(t, t')$ suffices as a template for both.

\subsection{Average versus expectation}\label{sec:growth-curves3}
The Gaussian model \eqref{Gaussian_growth_0} is equivalent to the following additive stochastic representation for the growth trajectory of a single plant:
\[
Y_i(t) = \mu(t) + \varepsilon_{i,t} + \eta_i(t) + \eta_0(t),
\]
where $\mu(t)$ is the mean trajectory.
The three deviations are independent zero-mean Gaussian perturbations.
Since the first two perturbations are independent and identically distributed for distinct plants, the average trajectory for infinitely many plants is
\[
\bar Y_\infty(t) = \ave\limits_{i \in \Nat} Y_i(t) = \mu(t) + \eta_0(t),
\]
which is not equal to  $\mu(t)$.
The population average is random, preferably continuous, but not necessarily differentiable.

\subsection{Mean versus predicted value}
We suppose here that the sample $\varphi$ consists of 12 plants, all of the same genotype, with the same treatment, each plant being measured daily from day~1 to day~40.
The mean trajectory is $\mu(i,t) = t/(\alpha + \beta t)$, the same for all plants.
The sample restriction $\mu\varphi$ is a point in $\Real^n$ with $n=480$.
The sample residual $(Y - \mu)\varphi$ or $(Y - \hat\mu)\varphi$ is also a point in $\Real^n$.

The covariance $\Sigma$ is a non-negative linear combination of the three covariance functions in~\eqref{Gaussian_growth_0}, whose sample restriction $\Sigma\varphi = W^{-1}$ is a matrix of order $n\times n$.
Then the conditional expected value is
\begin{equation}\label{eq:predicted}
E(Y\!\psi \given Y\!\varphi) = \mu\psi + \Sigma(\psi, \varphi) W (Y\!\varphi - \mu\varphi),
\end{equation}
where $\Sigma(\psi, \varphi) = \cov(Y\!\psi, Y\!\varphi)$ is the covariance matrix for two samples.
In practice, the predicted value is obtained by replacing all parameters with their maximum-likelihood estimates,
or REML estimates where applicable.
If a prior distribution were available, a Bayesian method could be used.

\subsection{Treatment effect}
The simplest way to formulate a model encompassing plants of different types is to allow some or all of the parameters to depend on genotype~$x$ and/or nutrient medium~$m$.
For example, the following versions are both compatible with \eqref{Gaussian_growth_0} 
\begin{align} \label{Gaussian_growth_1}
    E(Y_{i,t} \given x,m) &= \frac t {\alpha_x + \beta_{x,m} t}, \\ \allowbreak\label{Gaussian_growth_2}
    \cov(Y_{i,t}, Y_{j, t'} \given x,m) &= \sigma_0^2 \delta_{i,j}\delta_{t,t'} + \sigma_1^2 \delta_{i,j} K(t, t') + \sigma_2^2 K(t, t'), \\ \label{Gaussian_growth_3}
    \cov(Y_{i,t}, Y_{j, t'} \given x,m) &= \sigma_0^2 \delta_{i,j}\delta_{t,t'} + \sigma_1^2 \delta_{i,j} K(t, t') + \sigma_2^2\delta_{x,x'} K(t, t').
\end{align}
In both versions, the regression coefficients depend on genotype and treatment, while the variance components are constant.
Thus, the covariances in \eqref{Gaussian_growth_2} are independent of genotype and treatment.
In \eqref{Gaussian_growth_3}, the covariance for two plants of the same genotype is greater than the covariance for two plants of different genotypes.

The extension \eqref{Gaussian_growth_1} together with \eqref{Gaussian_growth_2}
is compatible with \eqref{Gaussian_growth_0}, but with different parameter values
for the four covariate-treatment combinations.
Likewise for \eqref{Gaussian_growth_1} together with \eqref{Gaussian_growth_3}.
In either case, the effect of treatment on plants of genotype $x$ is simply a parameter shift $\beta_{x,0} \mapsto \beta_{x,1}$, with a corresponding distributional shift, leaving the variance components fixed.
Given that all parameter components are positive, the treatment effect is 
$\tau_x = \log(\beta_{x,1}/\beta_{x,0})$.
If $\tau_0 = \tau_1$, i.e.,~the treatment effects are equal for both genotypes, we say that there is no covariate-treatment interaction.
If $\tau_0 = \tau_1 = 0$, there is no treatment effect for either genotype, in which case $Y \indep T \given X$.
The statement {\it ...growth trajectories are unaffected by treatment...} is understood in the statistical or distributional sense that the arms of the Markov kernel are equal.

\subsection{Treatment effect as a group action}
Aside from the three variance components, the model \eqref{Gaussian_growth_1} together with \eqref{Gaussian_growth_3} has six parameters $\alpha_0, \alpha_1, \beta_{00}, \beta_{01}, \beta_{10}, \beta_{11}$, all strictly positive.
The null sub-model for which $\beta_{x,0} = \beta_{x,1}$, implying $Y \indep T \given X$, has four parameters $\alpha_0,\beta_0$ for genotype~$0$ and $\alpha_1, \beta_1$ for genotype~1.
Thus, $\Theta_0 \cong \Real^4$, while the set of treatment effects is $\G = \Real^2$,
and $\Theta \cong \Theta_0\times\G$.
The treatment parameter is a group element $\tau=(\tau_0, \tau_1)$ whose action is
\[
(\alpha_0, \alpha_1, \beta_0, \beta_0, \beta_1, \beta_1) \buildrel \tau \over \longmapsto (\alpha_0, \alpha_1, \beta_0, \beta_0 e^{\tau_0}, \beta_1, \beta_1 e^{\tau_1}).
\]
It is immaterial whether the covariance is \eqref{Gaussian_growth_2} or \eqref{Gaussian_growth_3} or a combination.
The induced action on distributions $\Prob_\theta \mapsto \Prob_{\tau\theta}$ is a Lie-group homeomorphism called a flow;
see \textcite{farewell2026}. 


Reversing the roles of $X$ and $T$, the genotype effect in  \eqref{Gaussian_growth_1}, \eqref{Gaussian_growth_2} is also a group action, with $\G = \Real^3$ acting in a similar manner.
However, the genotype effect in \eqref{Gaussian_growth_1}, \eqref{Gaussian_growth_3} is not a group action because the null subset such that $Y \indep X \given T$ implies $\sigma_2^2 = 0$, which is a limit point, possibly not in the parameter space.

\subsection{Population average effect}
Whether the covariance is \eqref{Gaussian_growth_2} or \eqref{Gaussian_growth_3},
the average height at age~$t$ of infinitely many plants of genotype~$x$ is a random variable $\bar Y_{\infty}(x, t)$ whose distribution is a Gaussian process with
covariance $\sigma_2^2 K(t, t')$.
The mean is either $\mu_0(x,t) = t/(\alpha_x + \beta_{x,0} t)$ for controls, or $\mu_1(x,t) = t/(\alpha_x + \beta_{x,1} t)$ for the active treatment.
Unfortunately, the Markov kernel does not assign a joint distribution to outcomes for counterfactual assignments, so the difference of infinite averages is not a random variable.
Without resorting to a counterfactual model, the most that can be said is that the difference of expected averages
\[
\mu_1(x,t) - \mu_0(x,t) = \frac{(\beta_{x,0} - \beta_{x,1}) t^2} {(\alpha_x + \beta_{x,0} t) (\alpha_x + \beta_{x,1} t)}
\]
is not a function of the treatment effect in the parametric sense, but it is zero for $\theta \in \Theta_0$.

\section{Counterfactualism}\label{sec:counterfactualism}
\subsection{Stochastic process}
Let $k\ge 2$ be the number of treatment levels, let $\U \times [k]$ be the expanded index set, and let $Y \colon \U\times[k] \to \Real$ be the counterfactual value, here regarded as a real array indexed by units and treatments.
A probability distribution $\QProb$ on $\Real^{\U\times k}$ is called a counterfactual process.

Although $Y$ may regarded as a function $\U \to \Real^k$, it is better for
purposes of sampling to regard it as as a function $\U\times[k]\to\Real$.
Thus, a sample of size~$n$ is a 1--1 function $\psi \colon [n] \to \U\times[k]$, and
to each sample there corresponds a value $Y\!\psi \in \Real^n$ by composition.
By definition of a process, the finite-dimensional sample distributions $\QProb_\psi(A) = \QProb(\psi^{*-1}A)$ are mutually consistent under sub-sampling.

\subsection{Factual sampling}
A sample $\psi$ is called \emph{factual\/} if there exists a conventional sample $\varphi \colon [n]\to\U$ and an assignment $T\colon\U\to[k]$ such that $\psi = (\varphi, T\varphi)$.
In other words,
\[
\psi = (\psi_1, \ldots, \psi_n) = \bigl((\varphi_1, T\varphi_1), \ldots, (\varphi_n, T\varphi_n)\bigr) = (\varphi, T\varphi).
\]
Otherwise, if $\psi$ contains two distinct units $(u_1, t_1), (u_2, t_2)$ with $u_1 = u_2$, the sample is non-factual.

The product set $\dscf \U n \times [k]^n$ of factual samples is a subset of all samples of size~$n$.
Moreover, a factual subsample is also factual, so the set of factual distributions $\QProb_{(\varphi,T\varphi)}$ is closed and mutually consistent under factual sub-sampling.
We identify $\QProb_{(\varphi, T\varphi)}$ with the Markov kernel $\Prob_\varphi(\cdot \given T)$.

\subsection{No interference}
Let $T \colon \U \to [k]$ be an assignment, and let $\varphi, \varphi'$ be two samples such that $\varphi\subset\varphi'$ in~$\U$, and hence that
$(\varphi, T\varphi) \subset (\varphi', T\varphi')$ in $\U\times[k]$.
On the assumption that $\#\varphi = n$ and $\#\varphi'=n+m$, consistency implies 
$\QProb_{(\varphi, T\varphi)}(A) = \QProb_{(\varphi', T\varphi')}(A \times \Real^m)$
for every $A\subset\Real^n$, in which case
\[
\Prob_\varphi(A \given T\varphi) = \Prob_{\varphi'}(A\times\Real^m \given T\varphi')
\]
for every $T$ and every $\varphi \subset \varphi'$.
In the notation of section~\ref{sec:interference}, $Y\!\varphi \indep T \given T\varphi$, 
showing that counterfactual consistency implies lack of interference.

\subsection{Free permutation}
Ordinarily, a covariate is a function on the index set, which means a function $(u,t) \buildrel X \over \longmapsto X_{u, t}$ on unit-treatment pairs.
In the counterfactual setting, however, a covariate is understood as a function $\U \to \X$, or a function on pairs that is constant in~$t$.

An element $\sigma$ in the symmetric group $\S_k$ acts on the index set by permutation of columns: $(u, t) \mapsto (u, \sigma(t))$.
An element in the \emph{free symmetric group} is a function $\U \to \S_k$, or a list of permutations $u \mapsto \sigma_u$, which acts on the index set by \emph{free\/} permutation in each row: $(u, t) \buildrel \sigma \over\longmapsto (u, \sigma_u(t))$.
Thus, a function on the index set is a covariate only if it is compositionally invariant under free permutation: $X = X\sigma$.

\subsection{No treatment effect}
A counterfactual process that is invariant with respect to free permutation is said to exhibit zero treatment effect.
This is a much stronger property than invariance with respect to permutation of treatment labels.
For example, the zero-mean Gaussian array with covariance
\[
\cov(Y_{u,t}, Y_{u',t'}) = 
\sigma_0^2 \delta_{u,u'} \delta_{t,t'} + \sigma_1^2 \delta_{u,u'} + \sigma_2^2 \delta_{t,t'}
\]
is distributionally invariant with respect to permutation of columns,
but it is not invariant with respect to free permutation unless $\sigma_2=0$.

The induced Markov kernel $T\mapsto \Prob_\varphi(\cdot \given T) = \QProb_{(\varphi, T\varphi)}$ is constant in~$T$ if and only if $\QProb$ is invariant under free permutation.

\subsection{Role in applications}\label{counterfactual_role}
If the context demands an answer to a genuinely counterfactual question, then a counterfactual process is absolutely necessary.
Otherwise, if all samples are factual, and all questions are concerned with observables, 
probabilistic calculations are restricted to the induced kernels $\Prob_\varphi(\cdot \given T\varphi)$.
In that case, nothing is gained from counterfactual speculation \parencite{dawid2000}.

\section{Degeneracy}
\subsection{Counterfactual array}
The remarks in the preceding section apply to all counterfactual processes, including those for which the distribution is degenerate at a point $K \in \Real^{\U\times k}$.
Degeneracy is assumed in large parts of the causal literature, apparently in a misguided attempt to avoid the drudgery and the perils of stochastic modelling.
As a result, the causal literature is overwhelmingly procedural.
Random sampling, i.e.,~random selection of units, is the sole stochastic component, without which there is no connection between in-sample values and extra-sample values.
The sampling scheme may be either simple random sampling or stratified random sampling, or something more complicated.
For simplicity, this discussion focuses on simple random sampling, which means that $\U = [N]$ is finite.

\subsection{Frequency as probability}
\subsubsection{Finite population}
Let $K$ be the degenerate array of order $N\times k$,  let $\varphi \colon [n]\to[N]$ be a sample,
and let $K\!\varphi$ be the $n\times k$ sub-array whose $(i, t)$-component is $K_{\varphi(i), t}$.
For $1 \le n \le N$ and $A \subset \Real^{nk}$, let $\Fr_n$ be the sub-array frequency distribution
\[
\Fr_n(A) = \frac 1 {\dscf N n} \sum_{\varphi \in \dscf N n} I(K\!\varphi \in A).
\]
In particular, $\Fr_N$ is the permutation distribution, i.e.,~the distribution of the randomly permuted array with components $K_{\sigma(i), t}$ with $\sigma$~uniform on permutations $[N]\to[N]$.
Thus, $\Fr_N$ is exchangeable with marginal distribution $\Fr_n(A) = \Fr_N(A\times\Real^{(N-n)k})$ for samples of size~$n\le N$.

On the assumption that the counterfactual values are distinct in $\Real^k$, the difference $\Fr_n - \Fr_1^{\otimes n}$ is positive on
distinct $n$-tuples, and negative on the remainder containing duplicates.
It follows that the total-variation norm satisfies $\norm{\Fr_n - \Fr_1^{\otimes n}} \le 1 - \dscf N n / N^n \simeq n(n-1)/(2N)$.

For a simple random sample $K\!\varphi \sim \Fr_n$, so all sampling probability calculations are equivalent to those based on $\Fr_N$ as an exchangeable counterfactual process.
Thus, provided that $n = o(N^{1/2})$, simple random sampling implies that the
counterfactual process has independent and identically distributed vector components for each unit $u\in \U$.
The same argument applies if a covariate is attached to each unit.

\subsubsection{Infinite population}
\textcite{vonmises1939, vonmises1964} sought to extend the notion of population frequency to a countably infinite population such as the natural numbers.
His requirement for a uniform distribution $G$ was the existence of a frequency limit
\[
G(B) = \lim_{n\to \infty} \frac{\#(B \cap[n])} n
\]
for some class $\F$ of events $B \subset\Nat$.
Additivity for disjoint events is automatic.
With such a distribution in place, von~Mises chose to regard $K$ as a random variable
$(\Nat, \F, G) \buildrel K \over \longrightarrow (\Real^k, \B(\Real^k), \Fr_1)$,
so that the induced distribution is the frequency limit $\Fr_1(A) = G(K^{-1} A)$,
i.e.,~the limiting fraction of units such that $K_u \in A$.
An array $K$ having this limit was termed a kollektiv.

One difficulty is that any $\sigma$-algebra that includes singletons in $\Nat$ also includes subsets that do not have a frequency limit, so $G$~does not exist.
von Mises's posthumous book was carefully analyzed in a memorable review by \textcite{lindley1966}. 
Frequentism was rightly dismissed as a dead end, but for entirely different reasons than those described here.

In the counterfactual literature, the transition from finite to infinite is achieved by pivoting from a sampling model to a stochastic model.
Despite claims to the contrary by \textcite[\Sec7.3]{imbens2015}, an iid process is not generated by random sampling from an infinite population.
The fact that the total variation norm $\norm{\Fr_n - \Fr_1^{\otimes n}}$ tends to zero  as $N \to \infty$ does not imply the existence of a limit.

\subsection{Virtual random sampling}
Much of the causal literature is based on frequency and random sampling, sometimes overtly, as in
\textcite[\Sec\Sec7.1, 11.1]{hernan2020}.  
Unlike a stochastic model, random sampling is in principle a matter of public record: either it was specified in the protocol and some effort was made to implement it, or it was not specified and not implemented.
In my experience, random sampling is virtually unknown in agricultural, biological and medical research---and for good reason.
Even if the budget permitted it, random sampling of plots in the field is strongly discouraged on grounds of efficiency of estimation, not to mention difficulties of farm management.

Random sampling of patients in a clinical trial is a different matter.
If the supply of material is so abundant that winnowing is needed, random sampling has a legitimate role: 
see \textcite[p.~85]{cox1958} or \textcite[\Sec2.2.1]{raudenbush2020}.
But no clinical trial in my experience has a protocol calling for random rejection of eligible volunteers.

Whether random sampling is a fact or a fiction, the pretense is equivalent to an assumption of independence of values for distinct units plus identity of distributions within strata.
In that case, the analysis in section~\ref{sec:counterfactualism} applies.
It should be borne in mind that independence of values for distinct units is almost always inappropriate in a spatial or temporal setting.
In that sense, imaginary random sampling may serve as a fig leaf for an inappropriate stochastic model or an inappropriate definition of treatment effect.

\subsection{Randomization analysis}
Let $T\varphi \colon[n]\to [k]$ be an assignment of $n=28$ units to $k=7$ varieties in a field trial.
For definiteness, the assignment is completely randomized subject to equal replication, and the response is yield.

The straightforward analysis is based on the treatment averages, using the pooled variance $s^2$ on 21 degrees of freedom for variance estimation.
All pairwise differences $\bar Y_r - \bar Y_s$ have the same variance, which is estimated by $s^2\!/2$, while the null distribution of standardized differences is either Student~$t$ or its randomization equivalent under permutation of units.
While these conclusions are justified by randomization, the analysis is inappropriate and possibly misleading because it ignores an essential part of the information that is available, namely the geometric configuration of plots, and the treatment arrangement that was actually employed.

The randomization analysis operates on the pretense that values for distinct units are exchangeable, which is demonstrably false given that adjacent plots have more strongly correlated yields than non-adjacent plots.
Even the simplest stochastic model along the lines of~\eqref{block-model}, with an isotropic covariance function in place of the block factor, suffices to show that not all pairwise differences are estimated with equal precision \parencite{mccullagh2006}. 
Pairs that happen to occur frequently in adjacent plots are estimated more accurately than pairs that never occur in adjacent plots.

These remarks should not be construed as a criticism of randomization as an integral part of experimental planning and design.  However, uniformity on permutations is not the most efficient randomization option.

\section{Main points}
{\everypar={\parindent 0pt \hangindent=15pt }
\noindent
(i)~The population is a mathematical abstraction, seldom finite.

(ii)~In the absence of a stochastic process, the population average is not well defined.

(iii)~Population relative frequency is not the same as probability.

(iv)~Population average is not the same as expectation.

(v) A stochastic model provides the structure within which effects are formulated and understood.

(vi)~Samples are not randomly selected.

(vii)~The pretence of random sampling is equivalent to an iid assumption.

(viii)~Treatment is an intervention, which is associated with a Markov kernel.

(ix)~The treatment effect is not necessarily a difference of population means; it is a group element acting on distributions.

(x)~No treatment effect means independence: $Y \indep T$ (or $Y \indep T \given X$).
}

\bigskip
\printbibliography

@book{bailey2008,
  author    = {Bailey, R. A.},
  title     = {Design of Comparative Experiments},
  publisher = {Cambridge University Press},
  year      = {2008}
}

@book{cox1958,
  author    = {Cox, D. R.},
  title     = {Planning of Experiments},
  publisher = {Wiley},
  address   = {New York},
  year      = {1958}
}

@article{dawid2000,
  author  = {Dawid, A. P.},
  title   = {Causal inference without counterfactuals},
  journal = {Journal of the American Statistical Association},
  volume  = {95},
  pages   = {407--424},
  year    = {2000}
}

@article{dinardo2013,
  author  = {Di Nardo, E. and McCullagh, P. and Senato, D.},
  title   = {Natural statistics for spectral samples},
  journal = {The Annals of Statistics},
  volume  = {41},
  pages   = {982--1004},
  year    = {2013}
}

@article{ding2017,
  author  = {Ding, P.},
  title   = {A paradox from randomization-based causal inference},
  journal = {Statistical Science},
  volume  = {32},
  pages   = {331--345},
  year    = {2017}
}

@misc{ding2023,
      title={A First Course in Causal Inference}, 
      author={Ding, P.},
      year={2023},
      eprint={2305.18793},
      archivePrefix={arXiv},
      primaryClass={stat.ME},
      url={https://arxiv.org/abs/2305.18793}, 
}

@article{farewell2026,
  author  = {Farewell, D. M. and Daniel, R. M. and Stensrud, M. J. and Huitfeldt, A.},
  title   = {Regression by composition (with discussion)},
  journal = {Journal of the Royal Statistical Society Series B: Statistical Methodology},
  year    = {2026},
  doi     = {10.1093/jrsssb/qkag112}
}

@book{fisher1925,
  author    = {Fisher, R. A.},
  title     = {Statistical Methods for Research Workers},
  publisher = {Hafner},
  address   = {New York},
  year      = {1925}
}

@book{fisher1935,
  author    = {Fisher, R. A.},
  title     = {The Design of Experiments},
  publisher = {Hafner},
  address   = {New York},
  year      = {1935}
}

@book{fisher1956,
  author    = {Fisher, R. A.},
  title     = {Statistical Methods and Scientific Inference},
  publisher = {Hafner},
  address   = {New York},
  year      = {1956}
}

@book{hernan2020,
  author    = {Hern{\'a}n, M. A. and Robins, J. M.},
  title     = {Causal Inference: What If},
  publisher = {Chapman \& Hall/CRC},
  address   = {Boca Raton},
  year      = {2020}
}

@book{imbens2015,
  author    = {Imbens, G. and Rubin, D.},
  title     = {Causal Inference},
  publisher = {Cambridge University Press},
  year      = {2015}
}

@book{kolmogorov1933,
  author    = {Kolmogorov, A. N.},
  title     = {Grundbegriffe der Wahrscheinlichkeitsrechnung},
  series    = {Ergebnisse der Mathematik},
  volume    = {2},
  publisher = {Springer},
  year      = {1933}
}

@article{lindley1966,
  author  = {Lindley, D. V.},
  title   = {Review of {Mathematical Theory of Probability and Statistics} by {R. von Mises} and {H. Geringer}},
  journal = {The Annals of Mathematical Statistics},
  volume  = {37},
  pages   = {747--754},
  year    = {1966}
}

@book{mccullagh2018tensor,
  author    = {McCullagh, P.},
  title     = {Tensor Methods in Statistics},
  edition   = {2},
  publisher = {Dover Publications},
  year      = {2018},
  isbn      = {9780486832692}
}

@article{mccullagh2006,
  author  = {McCullagh, P. and Clifford, D.},
  title   = {Evidence for conformal invariance of crop yields},
  journal = {Proceedings of the Royal Society A},
  volume  = {462},
  pages   = {2119--2143},
  year    = {2006},
  doi     = {10.1098/rspa.2006.1667}
}

@book{mccullagh2022,
  author    = {McCullagh, P.},
  title     = {Ten Projects in Applied Statistics},
  series    = {Springer Series in Statistics},
  publisher = {Springer},
  year      = {2022},
  address   = {Cham},
  isbn      = {978-3-031-14274-1},
  doi       = {10.1007/978-3-031-14275-8}
}

@book{vonmises1939,
  author    = {von~Mises, R.},
  title     = {Probability, Statistics and Truth},
  publisher = {MacMillan},
  address   = {New York},
  year      = {1939}
}

@article{vonmises1941,
  author  = {von~Mises, R.},
  title   = {On the foundations of Probability and Statistics},
  journal = {The Annals of Mathematical Statistics},
  volume  = {12},
  pages   = {191--205},
  year    = {1941}
}

@book{vonmises1964,
  author    = {von~Mises, R.},
  title     = {Mathematical Theory of Probability and Statistics},
  publisher = {Academic Press},
  address   = {New York},
  year      = {1964}
}

@article{nelder1965a,
  author  = {Nelder, J. A.},
  title   = {The analysis of randomised experiments with orthogonal block structure {I}. {Block} structure and the null analysis of variance},
  journal = {Proceedings of the Royal Society of London. Series A},
  volume  = {283},
  pages   = {147--162},
  year    = {1965}
}

@article{nelder1965b,
  author  = {Nelder, J. A.},
  title   = {The analysis of randomised experiments with orthogonal block structure {II}. {Treatment} structure and the general analysis of variance},
  journal = {Proceedings of the Royal Society of London. Series A},
  volume  = {283},
  pages   = {163--178},
  year    = {1965}
}

@article{neyman1935,
  author  = {Neyman, J. and Iwaszkiewicz, K. and Kolodziejczyk, St.},
  title   = {Statistical problems in agricultural experimentation (with discussion)},
  journal = {Supplement to the Journal of the Royal Statistical Society},
  volume  = {2},
  pages   = {107--180},
  year    = {1935}
}

@article{raudenbush2020,
  title   = {Randomized Experiments in Education, with Implications for Multilevel Causal Inference},
  author  = {Raudenbush, S. W. and Schwartz, D.},
  journal = {Annual Review of Statistics and Its Application},
  volume  = {7},
  number  = {1},
  pages   = {177--208},
  year    = {2020},
  doi     = {10.1146/annurev-statistics-031219-041205}
}

@article{speed1986a,
  author  = {Speed, T. P.},
  title   = {Cumulants and partition lattices, {II}: generalized $k$-statistics},
  journal = {Journal of the Australian Mathematical Society (Series A)},
  volume  = {40},
  pages   = {34--53},
  year    = {1985}
}

@article{speed1986b,
  author  = {Speed, T. P.},
  title   = {Cumulants and partition lattices, {III}: multiply indexed arrays},
  journal = {Journal of the Australian Mathematical Society (Series A)},
  volume  = {40},
  pages   = {161--182},
  year    = {1986}
}

@article{tukey1950,
  author  = {Tukey, J. W.},
  title   = {Some sampling simplified},
  journal = {Journal of the American Statistical Association},
  volume  = {45},
  pages   = {501--519},
  year    = {1950}
}

@article{wilk1957,
  author  = {Wilk, M. B. and Kempthorne, O.},
  title   = {Non-additives in a {Latin} square design},
  journal = {Journal of the American Statistical Association},
  volume  = {52},
  pages   = {218--236},
  year    = {1957}
}

\newpage
\section*{Appendix 1: Related topics}\label{sec:appendix1}
\subsection*{Model construction}
The paper defines a regression process $\Prob$ as a sampling-consistent family of distributions satisfying \eqref{XR-exch}.
A regression model is a family of such processes $\Prob_\theta$ indexed by $\theta\in\Theta$.
Where a treatment is involved, the notion of \emph{no treatment effect\/} is associated with a sub-model $\Theta_0 \subset \Theta$,
such that $Y \sim \Prob_\theta$ for $\theta \in \Theta_0$ implies $Y \indep T \given X$;
the treatment effect is associated with a group such that $\Theta \cong \Theta_0 \times \G$.
Apart from two examples, the paper says nothing about how to construct a regression process,
i.e.,~how to incorporate the given covariates and relationships into~$\Prob$.

\subsection*{Graphs}
A graphical diagram consisting of nodes representing units or variables and edges representing interaction among variables may be useful in two quite distinct settings.
Either $G \colon \U^2 \to \{0,1\}$ is a given symmetric (undirected) graph encoding the topology by identifying pairs that are neighbours in~$\U$,
in which case the implied local-interaction model is of the Gibbs-Markov type.
In such cases, $\U$ is typically an additive group, $G$~is invariant with respect to translation, and the interaction coefficients are homogeneous, as in a stationary Markov chain.
Alternatively, the state space is multivariate, say $Y_u \in \Real^k$, and observations on distinct units are independent and identically distributed.
In the latter case, the context may suggest a directed or undirected graph $G \colon [k]^2 \to \{0,1\}$ which encodes relationships among variables,
thus determining a family of distributions on~$\Real^k$.

In the plant-growth setting in \Sec{\ref{sec:illustration}, two of the relationships (time and plant) are topological, even though
none of the models considered in \Sec\ref{sec:homo} is of the Gibbs type.

\subsection*{Model selection}
In most applications, model selection also has a role to play.
Generally speaking, a simpler model is preferable provided that it is adequate for the task.
For example, a model in which the treatment effect varies from one covariate stratum to another usually contains
a sub-model in which the treatment effect is constant across strata.
If the stratum-to-stratum variation is sufficiently small, the simpler sub-model may be adequate,
Beyond that, the paper has little to say on the matter of model preference or selection strategies.

\subsection*{Compliance}
To each unit $u\in \U$ there corresponds a value $Y_u \in \State$, which is a point in the state space.
In a setting where the health of patients is monitored over time, it may be essential to include in $\State$
an absorbing state, also called the cemetery state, such that $Y_{u,t} \in \flat$ implies $Y_{u, s} \in \flat$ for $s \ge t$.
Thus, $Y_u(\cdot) \sim \Prob_u$ is a temporal process in which the state space may be $\Real \cup\{\flat\}$, or possibly $\Real^k \cup \{\flat\}$.
If the state space also records a \emph{cause of death\/}, one absorbing state is needed for each cause,
so $\State = \Real\cup\{\flat_1,\ldots,\flat_k\}$.

Compliance in a clinical trial is dealt with in a similar way.
At time~$t>0$ a patient may be compliant, meaning that the patient has thus far adhered to the protocol, or non-compliant otherwise.
A compliant patient shows up for her appointment and has her vital measurements recorded.
A non-compliant patient may show up and have her measurements taken, 
or she may not show up in which case she is deemed to be non-compliant.
Non-compliance is not necessarily an absorbing state.

Thus, compliance is a Boolean variable, an integral part of the response, which may be associated with treatment.
For example, an active ingredient that is highly efficacious but provokes an allergic reaction is likely to have a high non-compliance rate.
In all cases, each regression process is a probability distribution $\Prob$ on $\State^\U$.

\subsection*{Experimental unit}
The concept of an experimental unit as distinct from an observational unit plays a key role in experimental design and analysis.
In the context of growth curves, each plant is one experimental unit, but each plant-age pair $(i, t)$ is one observational unit.
The concept may be defined as an equivalence relation derived from the randomization distribution such that
\[
\hbox{\it EU}(u, u') = \left\{
	 \begin{array}{cl} 1 & \quad\hbox{if}\>\>\Pr(T_u = T_{u'}) = 1; \\ 
	 0 &\quad \hbox{otherwise.} \end{array} \right.
\]
Thus, {\it EU\/}~is a partition of the sample units into blocks
such that two units in the same block necessarily have the same treatment.

Traditionally, {\it EU\/}~is included as a block factor in the analysis of variance, so that the block mean square is
the denominator of the $F$-ratio for treatments, and the block variance component
is the dominant term in the variance of the estimated treatment effect.
In a field trial, however, a well-judged spatial covariance function is frequently more effective than the {\it EU}-block factor because
the latter necessarily introduces discontinuities at the block boundaries, which are artificial and  undesirable.

\subsection*{Unmeasured variables}
The selection of variables and relationships that are deemed relevant to the outcome is an essential aspect of scientific planning.
Clearly, a variable that is not recorded cannot feature in a stochastic model, so the
exchangeability condition \eqref{XR-exch} is concerned only with recorded variables and relationships.
If, after the fact, it becomes apparent that an overlooked variable may be relevant, we must consider
how that information might have been incorporated, and
how the apparent treatment effect should be interpreted in the absence of information that might reasonably have been available.


\section*{Appendix 2: Sharp null hypothesis}\label{sec:appendix2}
\subsection*{Neyman}
From the text of \textcite{neyman1935}  and the subsequent discussion, it seems likely that
Neyman did not initially realize that the null hypothesis (of no treatment effect) that he proposed
to test was not the same as the hypothesis that Fisher had in mind, in either book \parencite{fisher1925,fisher1935}.
Otherwise, in the context of a Latin square design, he would not have made the provocative and highly dubious assertion
\begin{quote} \it
It is commonly believed ... if there is no real differentiation
between treatment means, then both MS0 and MS1 are
unbiased and independent estimates of $\sigma^2$. This assumption,
which forms the basis of the $z$-test is false.
\end{quote}

Following a characteristically dyspeptic outburst of professional impoliteness, Fisher stated correctly that
\begin{quote}\it
Unbiasedness follows under the hypothesis that 
differences of treatments make no differences to the yields.
\end{quote}
His explanation involves independent Gaussian random variables, so Fisher's statement may be understood in the conventional sense of distributional equality of yields for the various treatments.

\subsection*{Sharp null hypothesis}
The term {\it sharp null hypothesis\/} refers to the subspace
in which the $k$ counterfactual values are identical for each unit.
Referring to Fisher's book {\it Design of Experiments}, \textcite[\Sec5.1]{imbens2015}  comment as follows: 
\begin{quote} \it 
Given data from a completely randomized experiment, Fisher was intent on assessing
the sharp null hypothesis (or exact null hypothesis, Fisher, 1935) of no effect of the
active versus control treatment, that is, the null hypothesis under which, for each unit in
the experiment, both values of the potential outcomes are identical. In this setting, Fisher
developed methods for calculating $p$-values.  
\end{quote}
This remark is echoed by \textcite{ding2017} as follows:
{\it Fisher (1935) focused on testing the sharp null
hypothesis of zero individual causal effect, and proposed the Fisher Randomization Test (FRT).}
A similar remark occurs on p.~26 of \textcite{ding2023}, but with a curiously ambiguous footnote:
\begin{quote} \it  Fisher (1935) did not use this form of $H_0$ since he did not use the notation
of potential outcomes. This form was due to Rubin (1980).
\end{quote}
In fact, Fisher did not use the \emph{concept\/} of potential outcomes, so he had no need for counterfactual notation.

\textcite{hernan2020} also discuss the sharp null hypothesis, but wisely they do not attribute it to Fisher.

Three passages in Fisher's book deal with the null hypothesis.
In section~8, Fisher remarks that
 \begin{quote}\it ...the null hypothesis must be exact, that it is free from vagueness and ambiguity,
   because it must supply the basis of the \lq\lq problem of distribution,\rq\rq\
   of which the test of significance is the solution.
\end{quote}
The lady-tasting-tea experiment is provided as an example where the problem of distribution is stated first as
\begin{quote}\it ...the hypothesis that the judgments given are in no way influenced by the order in which the ingredients have been added,
\end{quote}
and, on the following page, as
\begin{quote}\it
    ...the hypothesis that the subject possesses no sensory discrimination of the kind claimed.
\end{quote}
In the most relevant passage from section~21, which deals with randomization tests, 
Fisher considers the null hypothesis
\begin{quote}\it ...that the two series of seeds are random samples from identical populations...
\end{quote}
In summary, every null hypothesis considered by Fisher is a problem of distribution, or a distributional constraint.
A supplementary remark taken from \Sec8 confirms that distributional degeneracy is not intended:
\begin{quote} \it ...[errors of the second kind] have no meaning with respect to simple tests of significance, in which
   the only available expectations are those which flow from the null hypothesis being true.
\end{quote}
Sharpness in Fisher's writing is equivalent to lack of distributional dependence of $Y$ on~$T$;  it does not imply distributional degeneracy.

\section*{Freedom and the $F$-ratio}
Fisher's sample variance ratio $\normsq {P_\X Y} / \normsq {P_{\X^\perp} Y}$ is best viewed a function of two arguments, 
$a= \pm Y/\norm Y$ and $\X = \mathop{\rm span}(X)$, each argument being a subspace of~$\Real^n$.
Evidently, $F$~is an orthogonally invariant function on the Grassmannian: $F(H a, H\X) = F(a, \X)$.
For independent elements $H_1, H_2$ uniformly distributed with respect to Haar measure on~${\mathcal O}_n$,
the freely randomized ratio $F(H_1 a, H_2 \X)$ is distributed according to Fisher's distribution.
It follows that $F(H_1 a, \X) \sim F(a, H_2 \X) \sim F(H_1 a, H_2 \X)$ for arbitrary fixed subspaces of dimensions~$1$ and $\dim(\X)$.
In algebraic language, Fisher's distribution holds if $a,\X$ are ${\mathcal O}_n$-{\it free}, but relative freedom suffices.
Neither spherical symmetry of the matrix $X$ or the vector $Y$, nor independence is needed.

Given independent uniform random permutations $\tilde H_1, \tilde H_2$, the randomization distribution is that of 
$F(\tilde H_1 a, \tilde H_2 \X) \sim F(\tilde H_1 a, \X) \sim  F(a,  \tilde H_2\X)$,
where $a, \X$~are fixed subspaces.
Thus, the randomization distribution is associated with $\S_n$-freeness in the same way that Fisher's dstribution is associated with ${\mathcal O}_n$-freeness.
To the extent that the natural embedding $\S_n \subset {\mathcal O}_n$ is such that the uniform distribution on permutations is an adequate approximation for Haar measure on ${\mathcal O}_n$, the difference between distributions must be small for large~$n$.

\section*{Appendix 3: Kernel degeneracy}
\subsection*{The counterfactual kollektiv}
The Markov kernel is said to be trivial or degenerate if there exists a real array $K$, indexed by units and treatments,
such that $\Prob_u(\cdot \given T)$ is degenerate at the point $K(u,T_u)$.
Degeneracy appears to have a certain logical-positivist, or frequentist, appeal in which the counterfactual array plays the role of the kollektiv in the sense of 
\autocite{vonmises1939, vonmises1941}.
But degeneracy conflicts with considerations of exchangeability and other symmetries such as those leading to~\eqref{block-model}.
For example, no treatment effect for a degenerate kernel means equality of $K$-values for each unit, which is  universally agreed to be unacceptable.

\subsection*{Causal null subset}
Let $K$ be a counterfactual kollektiv, i.e.,~a finite array of real numbers indexed by units and treatments.
Certain population arrays exhibit a non-zero causal effect, while others are null.
Let $\K^0 \subset \Real^{\U \times[k]}$ be the null subset exhibiting exactly zero causal effect.
It is agreed that the constant matrices are null, so $\K^0$ is not empty.
Here, we address the question:
Which matrices belong to $\K^0$, and which do not?

The following are five properties that might or might not be required.
(i)~$\K^0$ contains the subspace $\Real^\U \otimes \one_k$ consisting of matrices that are constant in each row;
(ii)~if $K$ is null, so also is every scalar multiple;
(iii)~if $K, K'$ are both null, then  $K + K'$ is also null;
(iv)~$\K^0$~is closed under finite permutation of units and under permutation of treatments;
(v)~if $K$ is null, every rectangular sub-array is also null.

The first four conditions seem uncontroversial.
The fifth implies that if the treatment has no causal effect in the population,
it has no causal effect in any sub-population.
The ordinary meaning of the adjective causal gives this condition a strong appeal, 
especially for abstract infinite populations or finite populations whose members are not well delineated.
Nevertheless, the sub-array condition is satisfied only by matrices that are constant in every row.
This conclusion is unsatisfactory.

The Neyman null subset \parencite{neyman1935} consists of matrices whose column means are equal;
this is the subspace of dimension $Nk - k+1$ for which the treatment mean square is zero.
It satisfies the first four conditions, but not the last.
Cox's version of the Neyman subset is the set of matrices for which the treatment mean square
is equal to the interaction mean square \parencite{cox1958}.  
This subset, derived via reverse-martingale considerations, is a manifold of dimension $Nk-1$, which is not a vector subspace; it satisfies (i), (ii) and (iv), but not~(iii) or~(v). 
In fact, however, all five conditions are satisfied but only if (iii) and (v) are interpreted in the 
distributional sense explained in sections~\ref{sec:free-convolution} and \ref{sec:sub-sampling}.

Von Mises recognized that stability under sub-sampling was the key for his theory of kollektives,
and his 1939 book contains a full section on {\it the principle of the impossibility of a gambling system}.
\textcite[\Sec4]{fisher1956} was also keenly aware that \lq recognizable subsets\rq\ must be avoided.
But it was on precisely this point that von~Mises's theory of place selection foundered.
After providing a detailed counter-example in his review of von~Mises's posthumous book, 
\textcite{lindley1966}  offered the following devastating assessment:
\begin{quote}\it
   The position, as I see it, of von~Mises's work on the foundations of probability is that it is an avenue which appears to lead to a dead end.
   Such avenues have to be explored, for how else do we know they are dead?
\end{quote}
The crux of the problem for both kollektives and counterfactual arrays is intimately connected with condition~(iv).

\subsection*{Degeneracy resolution}\label{sec:degeneracy-resolution}
In the counterfactual setting, the selection problem is resolved externally, by independent random selection or uniform random permutation, at least if $\U$~is concrete and finite.
This means that $\K_{N,k}$ consists of freely randomized matrices $Y \sim \sigma Y \tau'$
whose distribution is invariant under row and column permutation.
We say that $\K$ is a set of random matrices, but mathematically it is a convex set of probability distributions.
The extreme points are the randomly-permuted arrays 
$\sigma K \tau'$ with components $Y_{i,j} = K_{\sigma(i), \tau(j)}$, 
where $(\sigma,\tau)$ is uniformly distributed on the product group.
Provided that the second moments of $Y \sim \Prob$ are finite, exchangeability implies
\begin{equation}\label{eq:covariance}
\cov(Y_{u,t}, Y_{u',t'}) = \Sigma_0 + \Sigma_1 \delta_{u,u'} + \Sigma_2 \delta_{t,t'} + \Sigma_{12} \delta_{u,u'} \delta_{t,t'}
\end{equation}
for certain coefficients $\Sigma_0, \Sigma_1, \Sigma_2, \Sigma_{12}$ depending on~$\Prob$.
The coefficients for each extreme point $\sigma K \tau'$ are homogeneous quadratics in~$K$,
called product $k$-statistics,
such that $\Sigma_{12}$ is the interaction mean square,
$k\Sigma_1 + \Sigma_{12}$ is the row mean square,
$N\Sigma_2 + \Sigma_{12}$ is the treatment mean square, and
\[
\Sigma_0 = -\Sigma_1/N - \Sigma_2/k + \Sigma_{12}/(Nk).
\]
The Neyman null subset consists of exchangeable random matrices such that the 
expected treatment mean square is zero.
The Cox version is the subset satisfying $\Sigma_2 = 0$, which means that the treatment mean square and the interaction mean square are equal in expectation.
In the Gaussian case, $\Sigma_2=0$ implies $Y \indep T$.

\subsection*{Free convolution}\label{sec:free-convolution}
The statement that $\K$ is an additive semi-group consisting of exchangeable random matrices $X,Y,\ldots$,
means that $\K$~is a set of distributions, so the additive operation is
not matrix addition or distributional addition, but free convolution.
Free convolution means that $X\sqplus Y$ is the [distribution of the] random matrix
\[
(X \sqplus Y)(i,t) = X(\sigma_1(i), \tau_1(t)) + Y(\sigma_2(i), \tau_2(t)),
\]
where $(\sigma_1, \tau_1), (\sigma_2, \tau_2)$ are independent and uniform on the product group.
In particular, auto-convolution $Y^{\sqplus 2} = Y \sqplus Y$ is not the same as addition.
In fact, $\cov(X\sqplus Y) = \cov(X) + \cov(Y)$, which implies $\cov(Y^{\sqplus 2}) = 2 \cov(Y)$,
as opposed to $\cov(2Y) = 4 \cov(Y)$.

\subsection*{Sub-sampling}\label{sec:sub-sampling}
The statement that $\K$ is a projective system under sub-sampling, means 
(i)~each $\K_{N,k}$~is a semi-group;
(ii)~for each rectangular sub-array $\varphi$ of order $n \times k'$,
$X \in \K_{N,k}$ implies $X\varphi \in \K_{n,k'}$;
(iii)~the subsample projection is a homomorphism: $(X \sqplus Y)\varphi = X\varphi \sqplus Y\!\varphi$.
In the present setting, each $\K_{N,k}$ is an additive semi-group consisting of exchangeable
random matrices, and the homomorphism means equality in distribution
$(X \sqplus Y)\varphi \sim X\varphi \sqplus Y\!\varphi$.

The statement that $\K^0 \subset \K$ is a projective subsystem has the obvious meaning:
(i)~each $\K^0_{N,k} \subset \K_{N,k}$ is a sub-semi-group;
(ii)~the sub-semi-group property is preserved under subsampling.

The Cox version of the null subset consists of exchangeable random matrices $X \sim \Prob$ satisfying $\Sigma_2(\Prob) = 0$;
this is a projective sub-system, closed under subsampling.
In that distributional sense, no \lq causal\rq\ effect in the population implies no causal effect in every subset.
The Neyman version is a sequence of sub-semi-groups defined in $\K_{N,k}$ by the condition
$N \Sigma_2 + \Sigma_{12} = 0$;
these are not closed under subsampling.

For both the Cox version and the Neyman versions of the null subset, $X, Y \in \K^0$ implies $X\sqplus Y \in \K^0$, so each null subset is a sub-semigroup, closed under addition. 
However, the Cox version is also a projective subsystem, closed under subsampling.
First, the unrestricted set of exchangeable random matrices is a projective system in the sense that for each product sample $\varphi$ of size $n \times k'$,
$X \in \K_{N,k}$ implies that the sub-matrix $X\varphi \in \K_{n,k'}$ is also exchangeable.
Moreover, a null matrix $X\sim\Prob\in \K^0_{N,k}$ in the sense $\Sigma_2(\Prob) = 0$ implies $\Sigma_2(\Prob_\varphi) = 0$ and hence $\Prob_\varphi \in \K^0_{n,k'}$ is also null.
Thus, the sequence of Cox-null sub-semigroups is a projective subsystem.
In that mathematical sense of a projective subsystem, no \lq causal\rq\ effect in the population implies no causal effect in every sub-population.

\subsection*{Relevance of random selection}
The proposed resolution is relevant in applications only to the extent that the
observed sample can plausibly be regarded as a simple random sample from the population,
or more generally, a simple random product sample from a product population.
This set-up requires either population finiteness plus actual random selection, or at least
an argument explaining why every population unit has equal inclusion probability.
If the population has a spatial or temporal component such that future units
or remotely-situated units are inaccessible, such an argument is obviously futile.
\textcite[p.~227]{wilk1957} are almost apologetic in applying their random-sampling scheme
to Latin squares in the field:
\begin{quote}\it
    There appears to be no reasonable case for considering the usual agronomic Latin square experiment to have an origin such as the random sampling of rows and columns here considered...
\end{quote}
In my own experience of statistics applied to scientific research,  I have not encountered a single project,
either with human subjects or laboratory animals, 
 where simple random selection was considered, let alone carried out.
Automatic or uncritical acceptance of the random-sampling claim where no random selection has occurred is a troubling phenomenon, which casts doubt on the professional judgment of the statistician.
Nonetheless, I do not rule out the possibility that there may be commercial or administrative applications in which
a reasonable case can be made that the observed sample is effectively a simple random sample or product sample.

\section*{Appendix 4: Technical matters}
\subsection*{Free convolution}\label{sec:free_convolution}
Freedom is a reference to group action.
A group $\G$ acting on a set $\X$ also acts on the product set $\X^n$ in one of two ways.
Either $g\in \G$ sends $(X_1,\ldots, X_n)$ to $(g X_1, \ldots, g X_n)$, or
$g \in \G^n$ sends $(X_1,\ldots, X_n)$ to $(g_1 X_1,\ldots, g_n X_n)$.
Freeness implies the latter extension.

The concept of free convolution can be found in the discussion of $k$-statistics and polykays by \textcite{tukey1950}.  
The same concept and the same terminology applies to random Hermitian matrices, where the unitary group acts by conjugation, and does so freely on all matrices.
The concept of a projective system of probability distributions in section~\ref{sec:sub-sampling} is equivalent to Kolmogorov consistency~\eqref{Kolmogorov_consistency} applied to a family of distributions or processes.
It is closely related to the concept of a reverse martingale, or what Tukey calls inheritance on the average: see \textcite{speed1986a,speed1986b}.
The same concept arises in the theory of free probability as it relates to spectral sampling and spectral $k$-statistics \parencite{dinardo2013};
see also \textcite[\Sec4.8.2]{mccullagh2018tensor}.

\subsection*{Reverse martingale}\label{sec:reverse_martingale}
A product sample of size $n_1 n_2$ taken from the population $[N_1]\times[N_2]$
is a pair $\varphi = (\varphi_1, \varphi_2)$ in which $\varphi_1\colon [n_1] \to [N_1]$ and $\varphi_2 \colon [n_2] \to [N_2]$ are samples, i.e.,~1--1 maps.
For brevity, we write $n = (n_2, n_2)$, $[n] = [n_1]\times [n_2]$, $[N] = [N_1]\times [N_2]$, and $\varphi\colon [n]\to[N]$ for the product sample.
A simple random product sample is random sample uniformly distributed on the set of product samples.

A sequence of functions $T_{n}\colon \Real^{n} \to \Real$ is called a
{\it reverse martingale} if, for every $X \in \Real^{N}$ and every simple random product sample,
\[
E \bigl(T_n(X \varphi) \given X\bigr) = T_N(X).
\]
Let $T, T'$ be reverse martingales.
Then every linear combination is a reverse martingale.
The most important examples are the homogeneous polynomial symmetric functions.
Evidently, the average $T_n(X) = \bar X_{\subdot\subdot}$ is a symmetric function of degree one,
which is also a reverse martingale.
A symmetric function of degree one is a reverse martingale only if it is a scalar multiple of $\bar X_{\subdot\subdot}$ with constant coefficient independent of~$n$.

The space of homogeneous quadratic reverse martingales for two-way arrays has dimension~4.
One basis consists of the monomial symmetric functions:
\begin{align*}
m_{12} &= \frac 1 {n_1 n_2} \sum_{i,j} X_{i,j}^2, \\ \allowbreak
m_1 &= \frac 1 {\dscf{n_1} 2 n_2} \sum_{i\neq i'} X_{i,j} X_{i', j}, \\ \allowbreak
m_2 &= \frac 1 {n_1 \dscf{n_2} 2} \sum_{j\neq j'} X_{i,j} X_{i, j'}, \\
m_0 &= \frac 1 {\dscf{n_1}2 \dscf{n_2} 2} \sum_{i\neq i', j\neq j'}X_{i,j} X_{i', j'}.
\end{align*}
The more convenient basis consists of the product $k$-statistics:
\begin{align*}
k_{12} &= m_{12} - m_1 - m_2 + m_0; \\
k_1 &= m_1 - m_0; \\
k_2 &= m_2 - m_0; \\
k_0 &= m_0.
\end{align*}
The monomials are the product moments of the randomized counterfactual array $Y = \sigma K \tau'$ in section~\ref{sec:degeneracy-resolution};
the $k$-statistics $\Sigma_1 = k_1(K)$, $\Sigma_2 = k_2(K)$ and $\Sigma_{12} = k_{12}(K)$
are the covariance components in \eqref{eq:covariance}.

\end{document}